\documentclass[12pt, reqno, a4paper]{amsart}

\usepackage[
  a4paper,
  textwidth=16cm,
  textheight=23cm,
  centering
]{geometry}

\usepackage{mathtools}
\usepackage{amssymb}
\usepackage{mathrsfs}
\usepackage{bm}

\usepackage[T1]{fontenc}
\usepackage[utf8]{inputenc}
\usepackage{lmodern}
\usepackage{textcomp}
\usepackage{microtype}

\usepackage{xcolor}
\usepackage[shortlabels]{enumitem}
\usepackage{indentfirst}
\usepackage{comment}
\usepackage{array}

\usepackage{graphicx}
\usepackage[justification=justified]{caption}
\usepackage[subrefformat=parens]{subcaption}
\usepackage{float}
\usepackage{placeins}
\usepackage{tikz}
\usepackage{tikz-cd}

\usepackage{hyperref}

\allowdisplaybreaks[3]
\numberwithin{equation}{section}

\theoremstyle{plain}

\newtheorem{theorem}{Theorem}[section]
\newtheorem{lemma}[theorem]{Lemma}
\newtheorem{corollary}[theorem]{Corollary}
\newtheorem{proposition}[theorem]{Proposition}

\theoremstyle{definition}

\newtheorem{definition}[theorem]{Definition}
\newtheorem{remark}[theorem]{Remark}
\newtheorem{example}[theorem]{Example}

\newtheorem*{maintheorem1}{Theorem~\ref{thm:main1}}
\newtheorem*{maintheorem2}{Theorem~\ref{thm:main2}}

\newtheorem*{maincor1}{Corollary~\ref{cor1}}

\newcommand{\cD}{\mathcal{D}}

\newcommand{\cT}{\mathcal{T}}

\newcommand{\stab}[2]{\operatorname{Stab}_{#1}\left(#2\right)}

\newcommand{\cinput}[2]{%
  \lower#1pt\hbox{\input{#2}}%
}

\subjclass[2020]{20F65}

\begin{document}

\keywords{Thompson's groups, quasi-retract, undistortion}

\title{Quasi-retracts of Thompson's groups $F$ and $T$}

\author{Yuya Kodama}
\address{
  Graduate School of Science and Engineering,
  Kagoshima University,
  1-21-35 Korimoto, Kagoshima,
  Kagoshima 890-0065,
  Japan
}

\email{yuya@sci.kagoshima-u.ac.jp}
\date{}

\begin{abstract}
  We show that Thompson's group $F$ quasi-retracts onto $F \times F$ and Thompson's group $T$ quasi-retracts onto $F$.
  Geometrically, this means that $F \times F$ sits inside $F$ and $F$ sits inside $T$ in a sense stronger than being quasi-isometrically embedded.
\end{abstract}

\maketitle

\section{Introduction}
Thompson's groups $F, T$, and $V$ were introduced in the 1960s by Richard Thompson in his unpublished notes.
While Thompson's first motivation was logic, Thompson's groups have been extensively studied due to the rich ways of describing their elements and the deep properties they possess.
Notable recent achievements include the resolution of the amenability problem \cite{openai2026nonamenable} (see also \cite{kim2026note,juschenko2026note}) and the proof that Thompson's groups are sofic \cite{chaudkhari2026thompson}.
Even such results do not fully reveal the large-scale geometry of Thompson's groups.

One of the most fundamental problems in geometric group theory is to determine whether two finitely generated groups are quasi-isometric.
Since Thompson's groups are finitely generated, it is natural to ask whether they are quasi-isometric to one another.
However, the standard quasi-isometry invariants of $F$, $T$, and $V$---including amenability---either coincide or are difficult to compute.

If two finitely generated groups are quasi-isometric, then each is a quasi-retract of the other (in the sense of Alonso \cite{alonso1994finiteness}), and hence quasi-isometrically embeds into the other.
It is known that $F\times F$ quasi-isometrically embeds into $F$ \cite{burillo1999quasi}.
More generally, Guba and Sapir showed that $F$ contains quasi-isometrically embedded subgroups of the form $F^n \times \mathbb{Z}^m$ \cite{MR1725439,guba1997diagram}.
It is also known that $F$ quasi-isometrically embeds into \(T\) \cite{burillo2009metric}.
In this paper, we strengthen these results to quasi-retractions.
\begin{maintheorem1}
  Thompson's group $F$ quasi-retracts onto $F \times F$.
\end{maintheorem1}
\begin{maincor1}
  Thompson's group $F$ quasi-retracts onto $F^n \times \mathbb{Z}^m$ for $n, m \geq 0$ with $n+m>0$.
\end{maincor1}
\begin{maintheorem2}
  Thompson's group $T$ quasi-retracts onto $F$.
\end{maintheorem2}

These also answer a problem posed by Zaremsky in the Oberwolfach report~\cite[Question 100]{burillo2019cohomological} affirmatively.

This paper is organized as follows:
in Section~\ref{sec:Preliminary}, we recall the definitions of Thompson's groups and quasi-retractions of metric spaces.
In Subsection~\ref{subsec:QR_F_FF}, we construct a map from $F$ to $\stab{F}{1/2}$, which is isomorphic to $F \times F$.
The key idea is to construct, for each dyadic point $a \in (0, 1)$, an element $\sigma_a\in F$ sending $1/2$ to $a$ in a way ``compatible'' with the binary expansion of $a$.
In Subsection~\ref{subsec:T_to_F}, we construct a map from $T$ to $F$.
For $T$, the key idea is to combine $\sigma_a$ with the half rotation $c$, so that $0$ is sent to $a$.
\section{Preliminaries} \label{sec:Preliminary}
\subsection{Thompson's groups} \label{subseq:Thompson}
In this subsection, we recall the definitions of Thompson's groups $F$ and $T$.
See \cite{cannon1996introductory} for details on Thompson's groups $F, T$, and $V$.
To represent elements in $F$, we use both piecewise linear maps and binary trees.

\begin{definition}
  \textit{Thompson's group $F$} is the group of orientation-preserving piecewise linear homeomorphisms on the closed unit interval $[0, 1]$ which satisfy the following conditions:
  \begin{enumerate}
    \item in each linear part, its slope is a power of $2$, and
    \item each breakpoint is in $\mathbb{Z}[1/2] \times \mathbb{Z}[1/2]$.
  \end{enumerate}
\end{definition}
For instance, the following maps are elements in $F$:
\begin{equation*}
  x_0(t) = \begin{dcases}
    2t                      & \left(0 \leq t \leq \frac{1}{4}\right)           \\
    t + \frac{1}{4}         & \left(\frac{1}{4} \leq t \leq \frac{1}{2}\right) \\
    \frac{t}{2}+\frac{1}{2} & \left( \frac{1}{2} \leq t \leq 1\right)
  \end{dcases}, \qquad
  x_1(t) = \begin{dcases}
    t                        & \left(0 \leq t \leq \frac{1}{2}\right)           \\
    2t - \frac{1}{2}         & \left(\frac{1}{2} \leq t \leq \frac{5}{8}\right) \\
    t + \frac{1}{8}          & \left(\frac{5}{8} \leq t \leq \frac{3}{4}\right) \\
    \frac{t}{2} +\frac{1}{2} & \left(\frac{3}{4} \leq t \leq 1\right)
  \end{dcases}.
\end{equation*}
It is known that these elements generate $F$ (cf.~\cite{cannon1996introductory}) and we fix $\{x_0, x_1\}$ as a generating set of $F$.

In this paper, we always consider the natural right action of $F$ on $[0, 1]$.
Hence we write $fg$ for $g \circ f$.
It is well known that the stabilizer subgroup $\stab{F}{1/2}$ is isomorphic to $F \times F$ (cf.~\cite{cannon1996introductory}).

Next, we describe elements of $F$ using binary trees.
A (rooted) binary tree is a tree with a unique distinguished vertex (\textit{root}) which has degree two, and every other vertex has either degree one (\textit{leaves}) or degree three.
A single vertex is also regarded as a binary tree.
A binary tree consisting of the root and two leaves is called a \textit{caret}.
For a positive integer $n$, let $\cT_n$ denote the set of binary trees with $n$ leaves.
Each binary tree gives a partition of the unit interval $[0, 1]$ as follows:
a root has the interval $[0, 1]$, and if a parent has the interval $[a, b] \subset [0, 1]$, then its left (resp.~right) child has the interval $[a, (a+b)/2]$ (resp.~$[(a+b)/2, b]$).
From this inductive process, leaves of the binary tree give a partition of $[0, 1]$.

\begin{figure}[tbp]
  \begin{center}
    \includegraphics[width=0.7\linewidth]{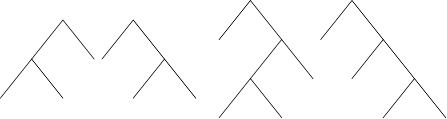}
  \end{center}
  \caption{Reduced pairs of binary trees of $x_0$ (on the left) and $x_1$ (on the right). }
  \label{fig:generators_x0_x1}
\end{figure}

Let $(A, B) \in \cT_n \times \cT_n$, and $[a_0, a_1],
  [a_1, a_2], \dots, [a_{n-1}, a_n]$ and $[b_0, b_1],
  [b_1, b_2], \dots, [b_{n-1}, b_n]$ (with $a_0=b_0=0$ and $a_n=b_n=1$) be the two partitions of $[0, 1]$ obtained from $A, B$, respectively.
By mapping each subinterval $[a_i, a_{i+1}]$ linearly onto $[b_i, b_{i+1}]$, we obtain an element of $F$.
It is known that this correspondence is surjective, and for any element in $F$, there exists a unique pair of binary trees with the minimal number of leaves (cf.~\cite{cannon1996introductory}).
We call these pairs of binary trees \textit{reduced}.
By identifying two pairs of binary trees in $(\bigcup_n \cT_n) \times (\bigcup_n \cT_n)$ if they give the same map, we obtain a one-to-one correspondence between elements of $F$ and equivalence classes of pairs of binary trees. From now on, we identify them.
For example, see Figure~\ref{fig:generators_x0_x1} for the associated reduced pairs of binary trees for $x_0$ and $x_1$.

Using this equivalence relation, we can observe the product of elements via binary trees.
For a pair of binary trees $(A, B)$, note that the pair of binary trees obtained by attaching a caret to the $i$-th leaf from the left of both $A$ and $B$ gives the same map as the original pair.
Hence for pairs $(A_1, B_1)$ and $(A_2, B_2)$, we can choose a common expansion $C$ of $B_1$ and $A_2$, and binary trees $A_1^\prime$ and $B_2^\prime$ such that $(A_1^\prime, C)$ and $(C, B_2^\prime)$ are equivalent to $(A_1, B_1)$ and $(A_2, B_2)$, respectively.
Then their product is represented by the equivalence class of $(A_1^\prime, B_2^\prime)$.

We then explain how to shrink a copy of an element of $F$ into a smaller interval using binary words.
Since every edge of a binary tree is either a left edge or a right edge, we label each left edge by $0$ and each right edge by $1$.
Reading the labels from the root to the leaves gives a set of binary words.
For a binary word $w=w_1 \cdots w_k$, we define $[w]$ as the subinterval
\begin{equation*}
  \left[\sum_{i=1}^k \frac{w_i}{2^i}, \sum_{i=1}^k \frac{w_i}{2^i}+\frac{1}{2^k} \right].
\end{equation*}
We set $[\epsilon]\coloneqq [0, 1]$, where $\epsilon$ is the empty word.
For a binary word $w$ on $\{0, 1\}$, let $T_w$ be the smallest binary tree whose set of leaf labels contains $w$.
Let $g \in F$ and $(A, B)$ be the reduced pair of binary trees corresponding to $g$.
For $(T_w, T_w)$ with the leaf $o$ corresponding to $w$, we construct a new pair of binary trees by attaching the root of $A$ (resp.~$B$) to the leaf $o$ of the first (resp.~second) $T_w$.
We denote the resulting element of $F$ by $g_{[w]}$.
Then the map $g_{[w]}$ acts on the interval $[w]$ as the affine rescaling of $g$ and fixes the complement of $[w]$.
With this convention, $T_{\epsilon}$ is the binary tree consisting of a single vertex, and $g_{[\epsilon]}=g$.
See also \cite{golan2019divergence} for the definition of $g_{[w]}$.

Let $(A, B)$ be a pair of binary trees.
If $u$ and $v$ are the binary words corresponding to the $i$-th leaves of $A$ and $B$, respectively, we call $u \to v$ a \textit{branch of the tree pair} $(A, B)$.
For a reduced pair of $g \in F$, we call $u \to v$ a \textit{branch of $g$}.

Finally, we recall the definition of Thompson's group $T$.
\begin{definition}
  Consider $S^1$ as the unit interval with $0$ and $1$ identified.
  Then \textit{Thompson's group $T$} is the group of orientation-preserving piecewise linear homeomorphisms on $S^1$ which satisfy the following conditions:
  \begin{enumerate}
    \item in each linear part, its slope is a power of $2$,
    \item each breakpoint is in $\mathbb{Z}[1/2] \times \mathbb{Z}[1/2]$, and
    \item it maps dyadic points to dyadic points.
  \end{enumerate}
\end{definition}
Observe that $\stab{T}{0}=F$ holds.
We define an element $c \in T$ by the half rotation
\begin{equation*}
  c(t)=
  \begin{dcases}
    t + \frac{1}{2} & \left(0 \leq t \leq \frac{1}{2}\right)  \\
    t - \frac{1}{2} & \left(\frac{1}{2} \leq t \leq 1 \right)
  \end{dcases}.
\end{equation*}
Note that $c^2=1$ and $c(0)=1/2$ hold.
It is also known that $T$ is generated by $F$ and $c$, and we fix $\{x_0, x_1, c\}$ as a generating set of $T$.
\subsection{Quasi-retractions} \label{subseq:quasi-retraction}
Given a finitely generated group $G$ with a finite generating set $S$, we write the word length of $g \in G$ with respect to $S$ as ${|g|}_S$, which is the smallest length of a word on $S \cup S^{-1}$ representing $g$, where $S^{-1} \coloneqq \{s^{-1} \mid s \in S\}$.
We always consider the word metric $d_S(g, h) \coloneqq {|g^{-1}h|}_S$ with respect to a fixed generating set $S$, and we simply write $d_G$ for $d_S$.
In this subsection, we recall the definition of quasi-retractions.
This notion was defined by Alonso \cite{alonso1994finiteness}.

Let $(X, d_X)$ and $(Y, d_Y)$ be metric spaces.
A map $f \colon X \to Y$ is called a \textit{coarse Lipschitz map} if there exist constants $C_1, C_2 \geq 0$ such that $d_Y(f(x), f(y)) \leq C_1d_X(x, y)+C_2$ holds for all $x, y \in X$.
For two metric spaces $X$ and $Y$, we define a coarse Lipschitz map $r \colon X \to Y$ to be a \textit{quasi-retraction} if there exist a coarse Lipschitz map $i \colon Y \to X$ and a constant $C \geq 0$ such that $d_Y(r(i(y)), y) \leq C$ holds for all $y \in Y$.
In this case, we say that $Y$ is a \textit{quasi-retract} of $X$ (or equivalently, $X$ \textit{quasi-retracts onto} $Y$).
\begin{remark} \label{rem:undistorted}
  Observe that if $Y$ is a quasi-retract of $X$, then $Y$ is quasi-isometrically embedded into $X$. In particular, for finitely generated groups $H \leq G$ (equipped with word metrics), if $H$ is a quasi-retract of $G$ with respect to the inclusion $i \colon H \to G$, then $H$ is undistorted in $G$ (namely, quasi-isometrically embedded by the inclusion).
  Note that every group homomorphism between finitely generated groups is always coarse Lipschitz.
\end{remark}
\section{Construction of quasi-retractions} \label{sec:construction_QR}
\subsection{\texorpdfstring{From $F$ onto $F\times F$}{From F onto F x F}} \label{subsec:QR_F_FF}
We fix $\{(x_i)_{[j]} \mid i, j \in \{0, 1\}\}$ as a generating set of $\stab{F}{1/2}$ (cf.~\cite[Proposition~9]{burillo1999quasi}).
As stated in Subsection~\ref{subseq:Thompson}, the group $\stab{F}{1/2}$ is isomorphic to $F \times F$.

Let $\cD \coloneqq \mathbb{Z}[1/2] \cap (0, 1)$.
Every $a \in \cD$ can be uniquely written in binary expansion as $a=.1$ if $a=1/2$, and as $a=.w_1 \cdots w_n 1$ with $w_i \in \{0, 1\}$ otherwise.
Note that for $a=.w_1 \cdots w_n1$, we have $a=\sum_{i=1}^n w_i/2^i+1/{2^{n+1}}$.

Let $u \to v$ be a branch of $g \in F$.
Since $g$ maps the interval $[u]$ linearly and orientation-preservingly onto $[v]$, it maps the left endpoint of $[u]$ to the left endpoint of $[v]$, and similarly maps the right endpoint of $[u]$ to the right endpoint of $[v]$.
In particular, since $.u1$ and $.v1$ are the midpoints of the subintervals $[u]$ and $[v]$, respectively, we have $g(.u1)=.v1$.
Moreover, for any binary word $w$, the construction of $g_{[w]}$ shows that $wu \to wv$ is a branch of $g_{[w]}$ (see \cite[Section~2]{golan2019divergence} for details).
Hence $g_{[w]}$ maps the endpoints of $[wu]$ to the corresponding endpoints of $[wv]$, and in particular $g_{[w]}(.wu1)=.wv1$, where $wu, wv$ denote their concatenations.

To construct an element of $\stab{F}{1/2}$ from any element in $F$, we define an ``adjustment element'' in $F$.
\begin{definition}
  For $a \in \cD$, we define $\sigma_a \in F$ by
  \begin{equation*}
    \sigma_a=
    \begin{dcases}
      1                                                   & (a=.1=\frac{1}{2})   \\
      \prod_{i=1}^n (x_0^{2w_i-1})_{[w_1 \cdots w_{i-1}]} & (a=.w_1 \cdots w_n1)
    \end{dcases},
  \end{equation*}
  where $w_1 \cdots w_{i-1}=\epsilon$ if $i=1$.
\end{definition}
\begin{example}
  For example, we have
  \begin{equation*}
    \sigma_{.01}=x_0^{-1}, \quad \sigma_{.101}=x_0 (x_0^{-1})_{[1]}.
  \end{equation*}
\end{example}
We begin with simple observations.
\begin{lemma} \label{lem:sigma_a_1/2}
  For every $a \in \cD$, we have
  \begin{equation*}
    \sigma_a \left( \frac{1}{2} \right)=a.
  \end{equation*}
\end{lemma}
\begin{proof}
  It is obvious if $a=1/2$.
  We first observe that $x_0(.1)=x_0(1/2)=3/4=.11$ and $x_0^{-1}(.1)=x_0^{-1}(1/2)=1/4=.01$ hold.
  Hence, by the observation above, we have
  \begin{equation*}
    {(x_0)}_{[w]}(.w1)=.w11, \quad {(x_0^{-1})}_{[w]}(.w1)=.w01
  \end{equation*}
  for every binary word $w=w_1 \cdots w_k$.
  Indeed, for ${(x_0)}_{[w]}$, since $w1 \to w11$ is a branch of ${(x_0)}_{[w]}$ and
  \begin{align*}
    [w1]  & =\left[ \sum_{i=1}^k \frac{w_i}{2^i}+\frac{1}{2^{k+1}}, \sum_{i=1}^k \frac{w_i}{2^i}+\frac{1}{2^{k+1}}+\frac{1}{2^{k+1}} \right],                                    \\
    [w11] & =\left[ \sum_{i=1}^k \frac{w_i}{2^i}+\frac{1}{2^{k+1}}+\frac{1}{2^{k+2}}, \sum_{i=1}^k \frac{w_i}{2^i}+\frac{1}{2^{k+1}}+\frac{1}{2^{k+2}}+\frac{1}{2^{k+2}} \right]
  \end{align*}
  hold, $.w1$ and $.w11$ are the left endpoints of $[w1]$ and $[w11]$, respectively.
  Similarly, for ${(x_0^{-1})}_{[w]}$, since $w10 \to w01$ is a branch of ${(x_0^{-1})}_{[w]}$ and
  \begin{align*}
    [w10] & =\left[ \sum_{i=1}^k \frac{w_i}{2^i}+\frac{1}{2^{k+1}}+\frac{0}{2^{k+2}}, \sum_{i=1}^k \frac{w_i}{2^i}+\frac{1}{2^{k+1}}+\frac{0}{2^{k+2}}+\frac{1}{2^{k+2}} \right], \\
    [w01] & =\left[ \sum_{i=1}^k \frac{w_i}{2^i}+\frac{0}{2^{k+1}}+\frac{1}{2^{k+2}}, \sum_{i=1}^k \frac{w_i}{2^i}+\frac{0}{2^{k+1}}+\frac{1}{2^{k+2}}+\frac{1}{2^{k+2}} \right]
  \end{align*}
  hold, $.w1$ and $.w01$ are the left endpoints of $[w10]$ and $[w01]$, respectively.
  Consequently, for $a=.w_1 \cdots w_n1$, we have
  \begin{equation*}
    \frac{1}{2}=.1 \xmapsto{x_0^{2w_1-1}} .w_1 1 \xmapsto{{(x_0^{2w_2-1})}_{[w_1]}} .w_1w_21 \xmapsto{{(x_0^{2w_3-1})}_{[w_1w_2]}} \cdots \xmapsto{{(x_0^{2w_n-1})}_{[w_1 \cdots w_{n-1}]}} .w_1 \cdots w_n 1=a,
  \end{equation*}
  which is the desired result.
\end{proof}
\begin{lemma} \label{lem:sigma_concatenation}
  For any binary words $u$ and $v$, we have
  \begin{equation*}
    \sigma_{(.uv1)}=\sigma_{(.u1)}{(\sigma_{(.v1)})}_{[u]}.
  \end{equation*}
\end{lemma}
\begin{proof}
  We first note that, by construction, for any binary words $w$ and $w^\prime$, the map $F \to F; g \mapsto g_{[w]}$ is a homomorphism and ${(g_{[w]})}_{[w^\prime]}=g_{[w^\prime w]}$ holds.
  Then for binary words $u=u_1 \cdots u_m$ and $v=v_1 \cdots v_n$, we have
  \begin{align*}
    \sigma_{(.uv1)}
     & = \prod_{i=1}^m(x_0^{2u_i-1})_{[u_1 \cdots u_{i-1}]}
    \prod_{j=1}^n (x_0^{2 v_j-1})_{[uv_1 \cdots v_{j-1}]}                                          \\
     & =\sigma_{(.u1)} \prod_{j=1}^n { \left( (x_0^{2 v_j-1})_{[v_1 \cdots v_{j-1}]}\right)}_{[u]} \\
     & = \sigma_{(.u1)} {\left(\prod_{j=1}^n (x_0^{2 v_j-1})_{[v_1 \cdots v_{j-1}]}\right)}_{[u]}  \\
     & =\sigma_{(.u1)} {(\sigma_{(.v1)})}_{[u]},
  \end{align*}
  which completes the proof.
\end{proof}
We now define the map which gives the first quasi-retraction. By Lemma~\ref{lem:sigma_a_1/2}, the map
\begin{equation*}
  R_F \colon F \to \stab{F}{1/2};
  g \mapsto g\left(\sigma_{g\left(\frac{1}{2}\right)}\right)^{-1}
\end{equation*}
is well-defined.
Moreover, if $g \in \stab{F}{1/2}$, since $\sigma_{1/2}=1$, we have $R_F(g)=g$.
Therefore it is sufficient to show the following:
\begin{proposition} \label{prop:R_F_1Lip}
  The map $R_F$ is a coarse Lipschitz map.
\end{proposition}
\begin{proof}
  We will show that $R_F$ is a $1$-Lipschitz map.
  We first show that
  \begin{equation*}
    {|\left(R_F(g)\right)^{-1} R_F(gs)|}_{\stab{F}{1/2}} \leq 1
  \end{equation*}
  holds for all $g \in F$ and $s \in \{x_0^{\pm 1}, x_1^{\pm 1}\}$.
  From the definition of $R_F$, we have
  \begin{align*}
    \left(R_F(g)\right)^{-1} R_F(gs)
     & =\left( g \left(\sigma_{g\left(\frac{1}{2}\right)}\right)^{-1} \right)^{-1} gs \left(\sigma_{(gs)\left(\frac{1}{2}\right)}\right)^{-1} \\
     & = \sigma_{g\left(\frac{1}{2}\right)} s \left(\sigma_{(gs) \left(\frac{1}{2}\right)}\right)^{-1}                                        \\
     & = \sigma_{g\left(\frac{1}{2}\right)} s \left( \sigma_{ s\left(g\left(\frac{1}{2}\right)\right)}\right)^{-1}.
  \end{align*}
  Hence it is sufficient to show that
  \begin{equation}
    \left\{{|\sigma_{a} s \left(\sigma_{ s\left( a \right)}\right)^{-1} |}_{\stab{F}{1/2}} \;\middle|\; s \in \{x_0^{\pm 1}, x_1^{\pm 1}\}, a \in \cD \right\} = \{0, 1\} \label{eq:lipschitz1}
  \end{equation}
  holds.

  Let $\tau_{s}(a) \coloneqq \sigma_{a} s \left(\sigma_{ s\left( a \right)}\right)^{-1} \in \stab{F}{1/2}$.
  To prove \eqref{eq:lipschitz1}, we first observe that if $s$ has a branch $u \to v$, then for any binary word $w$, we have
  \begin{align}
    \tau_s(.uw1)=\sigma_{.uw1} s \left(\sigma_{ s\left( .uw1 \right)} \right)^{-1}
     & = \sigma_{(.u1)} {(\sigma_{(.w1)})}_{[u]} s \left(\sigma_{ s\left( .uw1 \right)} \right)^{-1}\notag                      \\
     & = \sigma_{(.u1)} s {(\sigma_{(.w1)})}_{[v]} \left(\sigma_{ s\left( .uw1 \right)} \right)^{-1}\notag                      \\
     & = \sigma_{(.u1)} s {(\sigma_{(.w1)})}_{[v]} \left(\sigma_{ .vw1} \right)^{-1}\notag                                      \\
     & = \sigma_{(.u1)} s {(\sigma_{(.w1)})}_{[v]} \left( \sigma_{(.v1)} \left( \sigma_{(.w1)} \right)_{[v]} \right)^{-1}\notag \\
     & = \sigma_{(.u1)} s \left( \sigma_{(.v1)}  \right)^{-1}
    =\tau_s(.u1). \label{eq:cancel}
  \end{align}
  Indeed, since $u\to v$ is a branch of $s$, for any binary word $w$, the pair $uw \to vw$ appears as a branch after attaching carets iteratively to the corresponding leaves of a tree pair representing $s$.
  Hence $s(.uw1)=.vw1$ holds.
  Moreover, by a standard calculation in $F$, for every $f \in F$ we have $f_{[u]}s=sf_{[v]}$ (cf.~\cite[Lemma~2.6]{golan2019divergence}).
  Applying this with $f=\sigma_{(.w1)}$ gives the third equality above.
  The second and fifth equalities follow from Lemma~\ref{lem:sigma_concatenation}.

  Equation~\eqref{eq:cancel} shows that if $u \to v$ is a branch of $s$, then $\tau_s(.uw1)=\tau_s(.u1)$ for every binary word $w$.
  Since the domain words of the branches of $s$ are the leaf labels of the domain tree, every binary word either extends one of these domain words or is obtained by deleting zero or more letters from the end of one of them.
  Therefore, to determine $ \tau_s(a) $ for all $a \in \cD$, it suffices to consider $a=.z1$, where $z$ is obtained by deleting zero or more letters from the end of the domain word of some branch of $s$ (i.e.~$z$ is a prefix of such a domain word).
  In other words, it remains to compute \(\tau_s(.z1)\) for \(z\in E_s\), where
  \begin{align*}
    E_{x_0}      & \coloneqq\{\epsilon,0,1,00,01\},          \\
    E_{x_0^{-1}} & \coloneqq \{\epsilon,0,1,10,11\},         \\
    E_{x_1}      & \coloneqq\{\epsilon,0,1,10,11,100,101\},  \\
    E_{x_1^{-1}} & \coloneqq \{\epsilon,0,1,10,11,110,111\}.
  \end{align*}
  \begin{table}[H]
    \centering
    \begin{tabular}[t]{c|c|c}
      $s$ & $z$                 & $\tau_s(.z1)$      \\ \hline
      $x_0$
          & $\epsilon,\,0,\,01$ & $1$                \\
          & $1$                 & $(x_0)_{[0]}$      \\
          & $00$                & $(x_0)_{[1]}$      \\ \hline
      $x_0^{-1}$
          & $\epsilon,\,1,\,10$ & $1$                \\
          & $0$                 & $(x_0^{-1})_{[1]}$ \\
          & $11$                & $(x_0^{-1})_{[0]}$
    \end{tabular}
    \qquad
    \begin{tabular}[t]{c|c|c}
      $s$ & $z$              & $\tau_s(.z1)$      \\ \hline
      $x_1$
          & $1,\,10,\,101$   & $1$                \\
          & $\epsilon,\,100$ & $(x_0)_{[1]}$      \\
          & $0$              & $(x_1)_{[1]}$      \\
          & $11$             & $(x_1)_{[0]}$      \\ \hline
      $x_1^{-1}$
          & $1,\,11,\,110$   & $1$                \\
          & $\epsilon,\,10$  & $(x_0^{-1})_{[1]}$ \\
          & $0$              & $(x_1^{-1})_{[1]}$ \\
          & $111$            & $(x_1^{-1})_{[0]}$
    \end{tabular}
    \caption{The values of $\tau_s(.z1)$ for $z\in E_s$.
      See also Figure~\ref{fig:generators_x0_x1}.}
    \label{tab:tau_F}
  \end{table}
  It follows from Table~\ref{tab:tau_F} that equality~\eqref{eq:lipschitz1} holds.

  Finally, let $g, h \in F$ and set $n\coloneqq d_F(g, h)$.
  Choose generators $s_1, \dots, s_n \in \{x_0^{\pm 1}, x_1^{\pm 1}\}$ such that $gs_1 \cdots s_n=h$ holds.
  Then we have
  \begin{align*}
    d_{\stab{F}{1/2}}(R_F(g), R_F(h))
    =    & d_{\stab{F}{1/2}}\left(R_F(g), R_F(gs_1 \cdots s_n)\right)                                                           \\
    \leq & d_{\stab{F}{1/2}}\left(R_F(g), R_F(gs_1)\right)+d_{\stab{F}{1/2}}\left(R_F(gs_1), R_F(gs_1s_2)\right)                \\
         & + \cdots +d_{\stab{F}{1/2}}\left(R_F(gs_1 \cdots s_{n-1}), R_F(gs_1 \cdots s_n)\right)                               \\
    =    & {|\tau_{s_1}(a_1)|}_{\stab{F}{1/2}}+{|\tau_{s_2}(a_2)|}_{\stab{F}{1/2}}+\cdots + {|\tau_{s_n}(a_n)|}_{\stab{F}{1/2}} \\
    \leq & n,
  \end{align*}
  where $a_i \coloneqq (gs_1 \cdots s_{i-1})(1/2)$.
  This shows that the map $R_F$ is $1$-Lipschitz, and in particular, a coarse Lipschitz map.
\end{proof}
Now we obtain the first theorem in this paper.
\begin{theorem}\label{thm:main1}
  Thompson's group $F$ quasi-retracts onto $F \times F$.
\end{theorem}
\begin{proof}
  By Proposition~\ref{prop:R_F_1Lip}, the map $R_F$ is a coarse Lipschitz map, and we have already observed that $R_F(g)=g$ holds for every $g \in \stab{F}{1/2}$.
  Hence $\stab{F}{1/2}$ is a quasi-retract of $F$.
  Since $\stab{F}{1/2}\cong F\times F$, this completes the proof.
\end{proof}
By Remark~\ref{rem:undistorted}, this theorem gives an alternative proof of the following fact:
\begin{corollary}[{{\cite[Proposition 9]{burillo1999quasi}}}]
  The group $\stab{F}{1/2} \cong F \times F$ is undistorted in $F$.
\end{corollary}

In the rest of this section, we observe the behavior with respect to direct products of $F$ and $\mathbb{Z}$.
Let us recall the notion of a group retraction:
let $H \leq G$ be groups.
A homomorphism $r \colon G \to H$ is called a \textit{retraction} if $r{\restriction_{H}}=\mathrm{id}_H$ holds.
Note that a quasi-retraction may not be a group homomorphism.
Since group homomorphisms between finitely generated groups are always coarse Lipschitz, if $G$ and $H$ are finitely generated, then obviously every retraction $r\colon G \to H$ is a quasi-retraction.
See also \cite[Example~(3)]{alonso1994finiteness}.

We next recall that $F$ retracts onto an infinite cyclic subgroup.
For $g \in F$, the slope of $g$ near $0$, denoted by $g^\prime(0)$, is a power of $2$.
Define
\begin{equation*}
  r_0 \colon F \to \langle x_0\rangle; g \mapsto x_0^{\log_2 g^\prime(0)}.
\end{equation*}
Since every element of $F$ fixes $0$, for $f, g\in F$, we have
\begin{equation*}
  (fg)^\prime(0)=f^\prime(0)g^\prime(0).
\end{equation*}
Hence $r_0$ is a homomorphism.

Moreover, since $x_0$ has slope $2$ near $0$, we have $r_0(x_0^n)=x_0^n$ for every $n \in \mathbb{Z}$.
Thus $r_0$ is a retraction from $F$ onto $\langle x_0\rangle\cong\mathbb{Z}$.
Hence $F$ quasi-retracts onto $\mathbb{Z}$.

It is also immediate from the definition that if a group $G$ quasi-retracts onto a group $H$, then $G \times K$ quasi-retracts onto $H \times K$ for every finitely generated group $K$.
Indeed, if $r \colon G \to H$ and $i \colon H \to G$ give a quasi-retraction, then $r \times \mathrm{id}_K$ and $i \times \mathrm{id}_K$ give a quasi-retraction of $G \times K$ onto $H \times K$.

Since quasi-retractions are closed under composition (cf.~\cite[Lemma~1]{alonso1994finiteness}), we have:
\begin{corollary}\label{cor1}
  Thompson's group $F$ quasi-retracts onto $F^n \times \mathbb{Z}^m$ for $n, m \geq 0$ with $n+m>0$.
\end{corollary}
\begin{proof}
  By Theorem~\ref{thm:main1} and the observation above, $F^k$ quasi-retracts onto $F^{k+1}$ for every $k \geq 1$.
  Since quasi-retractions are closed under composition, it follows that $F$ quasi-retracts onto $F^k$ for every $k \geq 1$.

  On the other hand, applying the identity map to the first $n$ factors and the retraction $r_0 \colon F \to \langle x_0\rangle$ to the remaining $m$ factors gives a group retraction
  \begin{equation*}
    F^{n+m} \to F^n \times \langle x_0\rangle^m
    \cong F^n \times \mathbb{Z}^m.
  \end{equation*}
  Hence $F^{n+m}$ quasi-retracts onto $F^n\times\mathbb{Z}^m$.

  Consequently, $F$ quasi-retracts onto $F^n\times\mathbb{Z}^m$ for every $n, m \geq 0$ with $n+m>0$ since quasi-retractions are closed under composition.
\end{proof}
Again by Remark~\ref{rem:undistorted}, we have:
\begin{corollary}
  For $n, m\geq 0$ with $n+m>0$, the group $F^n \times \mathbb{Z}^m$ is undistorted in $F$.
\end{corollary}
\subsection{From $T$ onto $F$} \label{subsec:T_to_F}
We next construct a quasi-retraction from $T$ onto $F=\stab{T}{0}$.
Let $\cD_T \coloneqq \cD\cup \{0\}$, where $\cD=\mathbb{Z}[1/2]\cap(0,1)$.
Note that $f(\cD_T)=\cD_T$ holds for every $f \in T$.

For $a \in \cD_T$, we define $\rho_a \in T$ by
\begin{equation*}
  \rho_a=
  \begin{dcases}
    1         & (a=0),      \\
    c\sigma_a & (a \neq 0),
  \end{dcases}
\end{equation*}
where $c \in T$ and $\sigma_a$ are defined in Subsections~\ref{subseq:Thompson} and \ref{subsec:QR_F_FF}, respectively.
Then we have $\rho_a(0)=a$ for every $a \in \cD_T$.
Indeed, if $a=0$, then this is obvious.
If $a \neq 0$, then we have
\begin{equation*}
  \rho_a(0)=(c\sigma_a)(0)=\sigma_a(c(0))=\sigma_a\left(\frac{1}{2} \right)=a,
\end{equation*}
by Lemma~\ref{lem:sigma_a_1/2}.

We now define $R_T \colon T \to \stab{T}{0}=F; g \mapsto g \left(\rho_{g(0)}\right)^{-1}$.
Observe that $R_T(g) \in F$ for every $g \in T$ since $\rho_{g(0)}(0)=g(0)$ holds.
Moreover, if $g \in F$, then $g(0)=0$ and hence $\rho_{g(0)}=\rho_{0}=1 \in T$.
Therefore we have $R_T(g)=g$ for every $g \in F$.
It remains to show that $R_T$ is coarse Lipschitz.
\begin{proposition}\label{prop:R_T_Lip}
  The map $R_T$ is a coarse Lipschitz map.
\end{proposition}

\begin{proof}
  We first show that there exists a constant $C\geq 0$ such that
  \begin{equation*}
    {\left|
      \left(R_T(g)\right)^{-1}R_T(gs)
      \right|}_F
    \leq C
  \end{equation*}
  holds for every $g\in T$ and $s\in\{x_0^{\pm1},x_1^{\pm1},c\}$.

  From the definition of $R_T$, we have
  \begin{equation*}
    \left(R_T(g)\right)^{-1}R_T(gs)
    =
    \left(
    g\left(\rho_{g(0)}\right)^{-1}
    \right)^{-1}
    gs
    \left(\rho_{(gs)(0)}\right)^{-1}
    =
    \rho_{g(0)}s
    \left(\rho_{s(g(0))}\right)^{-1}.
  \end{equation*}
  Hence it suffices to bound
  \begin{equation*}
    {\left|
      \rho_a s
      \left(\rho_{s(a)}\right)^{-1}
      \right|}_F
  \end{equation*}
  uniformly for all $a\in\cD_T$ and $s\in\{x_0^{\pm1},x_1^{\pm1},c\}$.

  First assume that $s\in\{x_0^{\pm1},x_1^{\pm1}\}$.
  If $a=0$, then $s(a)=0$, and hence
  \begin{equation*}
    \rho_a s \left(\rho_{s(a)}\right)^{-1}=s.
  \end{equation*}
  Assume that $a\neq0$.
  Since $s$ fixes $0$, we also have $s(a)\neq0$.
  Therefore we have
  \begin{equation*}
    \rho_a s\left(\rho_{s(a)}\right)^{-1}
    =
    c\sigma_a s
    \left(c\sigma_{s(a)}\right)^{-1}
    =
    c\sigma_a s
    \left(\sigma_{s(a)}\right)^{-1}c
    =
    c\tau_s(a)c,
  \end{equation*}
  where $\tau_s(a)$ is defined in Subsection~\ref{subsec:QR_F_FF}.
  By Table~\ref{tab:tau_F}, we have
  \begin{equation*}
    \tau_s(a)
    \in
    X
    \coloneqq
    \{1\}
    \cup
    \left\{
    (x_i^{\pm1})_{[j]}
    \mid
    i,j\in\{0,1\}
    \right\}.
  \end{equation*}
  Moreover, by direct calculation, we can check that $c(x_i)_{[0]}c=(x_i)_{[1]}$ holds.
  Therefore $c\tau_s(a)c$ is also in $X$.

  Define
  \begin{equation*}
    C \coloneqq
    \max
    \left\{
    {|g|}_F
    \;\middle|\;
    g \in X \cup \{x_0, x_1\}
    \right\}.
  \end{equation*}
  Then, from the above argument, it is clear that
  \begin{equation*}
    {\left|
      \rho_a s
      \left(\rho_{s(a)}\right)^{-1}
      \right|}_F
    \leq C
  \end{equation*}
  holds for every $a \in \cD_T$ and every $s\in\{x_0^{\pm1}, x_1^{\pm1}\}$.

  It remains to consider the case $s=c$.
  If $a=0$, then $c(a)=1/2$, and hence we have
  \begin{equation*}
    \rho_0c\left(\rho_{1/2}\right)^{-1}
    =
    c(c\sigma_{1/2})^{-1}
    =
    c c^{-1}
    =
    1.
  \end{equation*}
  Similarly, if $a=1/2$, then $c(a)=0$, and we have
  \begin{equation*}
    \rho_{1/2}c\left(\rho_0\right)^{-1}
    =c
    \sigma_{1/2} c
    =
    c^2
    =
    1.
  \end{equation*}

  Suppose that $0<a<1/2$.
  Then we can write $a=.0w1$ with some binary word $w$.
  Note that $c(a)=.1w1 \neq 0$.
  By Lemma~\ref{lem:sigma_concatenation}, we have
  \begin{equation*}
    \sigma_a=x_0^{-1}{(\sigma_{(.w1)})}_{[0]}, \quad
    \sigma_{c(a)}=\sigma_{(.1w1)}=x_0 {(\sigma_{(.w1)})}_{[1]}.
  \end{equation*}
  Also, from the definition of $c$, we can observe that
  \begin{equation}
    {(\sigma_{(.w1)})}_{[0]}c=c{(\sigma_{(.w1)})}_{[1]} \label{eq:c_conjugate}
  \end{equation}
  holds.
  Therefore we obtain
  \begin{equation*}
    \rho_a c
    \left(\rho_{c(a)}\right)^{-1}
    =
    cx_0^{-1}{(\sigma_{(.w1)})}_{[0]}
    c{(\sigma_{(.w1)})}_{[1]}^{-1}
    x_0^{-1}c
    =
    cx_0^{-1}cx_0^{-1}c.
  \end{equation*}
  Since $(cx_0)^3=1$ and $c^2=1$ hold by direct calculations, we have $cx_0^{-1}cx_0^{-1}c=x_0$.
  Hence
  \begin{equation*}
    \rho_a c
    \left(\rho_{c(a)}\right)^{-1}
    =x_0,
  \end{equation*}
  whose word length is at most $C$.

  Similarly, suppose that $1/2<a<1$.
  In this case, we can write $a=.1w1$, and we have $c(a)=.0w1$.
  Again by Lemma~\ref{lem:sigma_concatenation}, we have $\sigma_a = x_0 {(\sigma_{(.w1)})}_{[1]}$ and $\sigma_{c(a)} = x_0^{-1} {(\sigma_{(.w1)})}_{[0]}$.
  By \eqref{eq:c_conjugate} with $c^2=1$ and $(cx_0)^3=1$, we obtain
  \begin{equation*}
    \rho_a c
    \left(\rho_{c(a)}\right)^{-1}
    =
    cx_0{(\sigma_{(.w1)})}_{[1]}c{(\sigma_{(.w1)})}_{[0]}^{-1}x_0c
    =
    cx_0cx_0c
    =
    x_0^{-1},
  \end{equation*}
  and its word length is also at most $C$.

  Consequently, from the above argument, we have
  \begin{equation*}
    \left|
    \rho_a s
    \left(\rho_{s(a)}\right)^{-1}
    \right|_F
    \leq C
  \end{equation*}
  for every $a\in\cD_T$ and every $s\in\{x_0^{\pm1},x_1^{\pm1},c\}$.

  Finally, let $g, h\in T$ and set $n\coloneqq d_T(g,h)$.
  Choose generators $s_1,\dots,s_n \in \{x_0^{\pm 1}, x_1^{\pm 1}, c\}$ such that $gs_1\cdots s_n=h$ holds.
  Then we have
  \begin{equation*}
    d_F(R_T(g),R_T(h))
    \leq
    \sum_{i=1}^n
    d_F\left(
    R_T(gs_1\cdots s_{i-1}),
    R_T(gs_1\cdots s_i)
    \right)
    \leq
    Cn
    =
    C\,d_T(g,h),
  \end{equation*}
  which completes the proof.
\end{proof}
We now obtain the second theorem in this paper.
\begin{theorem}\label{thm:main2}
  Thompson's group $T$ quasi-retracts onto $F$.
\end{theorem}
\begin{proof}
  By Proposition~\ref{prop:R_T_Lip}, the map $R_T$ is a coarse Lipschitz map.
  As we already observed, for $g \in F$, we have $R_T(g)=g$.
  Therefore $T$ quasi-retracts onto $F$.
\end{proof}
We finish this section by mentioning the following fact, which also follows from Remark~\ref{rem:undistorted}.
\begin{corollary}[{{\cite[Corollary~5.2]{burillo2009metric}}}]
  Thompson's group $F$ is undistorted in $T$.
\end{corollary}

\begin{remark}
  One may try to extend the above construction to Thompson's group $V$.
  However, the construction does not seem to admit a natural extension to $V$, since the arbitrary leaf permutations in $V$ contain much more information than the cyclic permutations in $T$;
  in particular, they are not determined by the image of a single point.
\end{remark}

\subsection*{Acknowledgements}
The author is partially supported by JSPS KAKENHI Grant Number JP26K16986.

\subsection*{Use of AI}
OpenAI's ChatGPT was used to assist with mathematical discussions and manuscript preparation.
All mathematical arguments, proofs, and conclusions have been independently verified by the author, who takes full responsibility for the content of this paper.
\bibliographystyle{plain}
\bibliography{references}
\end{document}